\documentclass[11pt]{amsart}
\usepackage{amssymb}
\usepackage{eurosym}
\usepackage{amsfonts}
\usepackage{amsmath}
\usepackage{enumerate}
\usepackage{color}
\usepackage{cite}

\usepackage{tikz}

\usetikzlibrary{patterns}

\newtheorem{theorem}{Theorem}[section]

\newtheorem{corollary}[theorem]{Corollary}

\newtheorem{example}[theorem]{Example}

\newtheorem{lemma}[theorem]{Lemma}

\newtheorem{proposition}[theorem]{Proposition}
\newtheorem{remark}[theorem]{Remark}

\numberwithin{equation}{section} \textwidth=15.5cm
\begin{document}
\title[Multiple periodic solutions for $p(t)$-Li\'{e}nard type equations]{Multiple periodic solutions for $p(t)$-Li\'{e}nard equations with a singular nonlinearity of attractive type}
\author{Petru JEBELEAN}
\address{Institute for Advanced Environmental Research, West University of Timi\c{s}oara,
Blvd. V. P\^{a}rvan 4,  Timi\c{s}oara, Romania,
E-mail : petru.jebelean@e-uvt.ro}
\author{C\u{a}lin \c{S}ERBAN}
\address{Department of Mathematics,
West University of Timi\c{s}oara,
Blvd. V. P\^{a}rvan 4,  Timi\c{s}oara, Romania, E-mail :
calin.serban@e-uvt.ro}

\begin{abstract}
\noindent We are concerned with the existence of multiple $T$-periodic solutions to an equation of type
$$
\left (|u'|^{p(t)-2} u' \right )'+f(u)u'+g(u)=h(t)\quad \mbox{ in }[0,T]
$$
where $p:[0,T]\to(1,\infty)$ with $p(0)=p(T)$ and $h$ are continuous on $[0,T]$, $f,g$ are also continuous on $[0,\infty)$, respectively $(0,\infty)$. The mapping $g$ may have an attractive singularity (i.e. $g(x) \to +\infty$ as $x\to 0+$). The  obtained results allow us to establish the existence of at least two, a finite odd number, or an infinite number of solutions. Our approach relies on a recent continuation theorem, Leray-Schauder degree and the method of lower and upper solutions.
\end{abstract}

\maketitle


\bigskip

\section{Introduction}
\noindent We deal with existence of multiple solutions to a $p(t)$-Li\'{e}nard periodic problem of type
\begin{equation}\label{pb1}
	\left \{
            \begin{array}{ll}
		      (\phi_{p(t)}(u'))'+f(u)u'+g(u)=h(t)\quad \mbox{ in }[0,T],\\
		      u(0)-u(T)=0=u'(0)-u'(T),
			\end{array}
\right.
\end{equation}
where $p:[0,T]\to(1,\infty)$ is continuous, with $p(0)=p(T)$ and
$$\phi_{p(t)}(x)=|x|^{p(t)-2}x \qquad (t\in [0,T], \; x\in \mathbb{R}).$$

\noindent The functions $f:[0,\infty)\to\mathbb{R}$, $g:(0,\infty)\to\mathbb{R}$ are continuous and $h\in C:=C([0,T]; \mathbb{R})$.
\medskip

Setting $C^1:= C^1 ([0,T]; \mathbb{R})$ and
$$C_T^1:=\{v\in C^1\ |\ v(0)-v(T)=0=v'(0)-v'(T)\},$$
a {\sl solution} of \eqref{pb1} is a function $u:[0,T]\to(0,\infty)$ with $u\in C_T^1$ and $\phi_{p(\cdot )}(u'( \cdot ))\in C^1$, which satisfies the differential equation in \eqref{pb1} everywhere on $[0,T]$.
\medskip

The restoring force $g$ is called {\it attractive} when
\begin{equation}\label{atcase}
 \lim_{x \to 0+} g(x) =  +\infty \quad \mbox{ and } \quad \lim_{x \to  \infty} g(x) = 0
 \end{equation}
and as $g$ is only defined on $(0,\infty)$, the emphasis is on the case where $g$ has a singularity at $0$; when in \eqref{atcase}  the first limit is $-\infty$ instead of $+\infty$, $g$ is called {\it repulsive}. The first existence results for the problem \eqref{pb1} when $p(t)\equiv p > 1$ is a constant seems to have been given by P. Jebelean and J. Mawhin \cite{[JMANS]} in both attractive and repulsive cases; also, see B. Liu \cite{[Liu]} for singular dissipative dynamical systems with vector $p$-Laplacian. Then, further generalizations and various existence results were obtained by many authors - see the references section in P. Jebelean, J. Mawhin and C. \c{S}erban \cite{[JeMaSe]}. Also, for comprehensive overviews on singular differential equations and their applications, we refer the reader to the monographs by I. Rach\r{u}nkov\'{a}, S. Stan\v{e}k and M. Tvrd\'{y} \cite{[RaStTv]} and P.J. Torres \cite{[To]}.

\medskip

In the sequel, for $v\in L^1([0,T]; \mathbb{R})$, we denote
$$\overline{v}:=\frac{1}{T}\int_0^T v(t)dt$$
and, throughout the paper, for two functions $u, v:[0,T] \to \mathbb{R}$, we write $u\leq v$ if $u(t) \leq v(t)$ for all $t\in[0,T]$, respectively $u< v$ if $u(t) < v(t)$ for all $t\in[0,T]$.
\medskip

The following existence result is proved in \cite[Theorem 1.1]{[JeMaSe]}.
\medskip

\noindent{\bf Theorem A.} {\it If there exists a constant $\alpha>0$ with $\displaystyle g(\alpha) \geq \max_{[0,T]}h$ and it holds
\begin{equation*}\label{conditieg}
\limsup_{x\to\infty}g(x)<\overline{h},
\end{equation*}
then problem \eqref{pb1} has at least one solution $u$ with $\alpha \leq u$.}

\medskip
\noindent Based on this, one concludes \cite[Corollary 1.2]{[JeMaSe]} that in the attractive case \eqref{atcase}, if $g:(0,\infty)\to (0,\infty)$, then a necessary and sufficient condition for the existence of at least one solution to problem \eqref{pb1} is $\overline{h}>0$.

\medskip

The first main theorem provides sufficient conditions for the existence of at least two solutions.
To state it,  we denote $p_-:=\displaystyle \min_{[0,T]} p$ and let $\lambda_{1, p_-}$ be the first eigenvalue of the negative $p_-$-Laplacian $u\mapsto -(\phi_{p_-}(u'))'$ with Dirichlet boundary conditions, that is
$$\lambda_{1, p_-}=(p_--1) \left ( \frac{ 2\, \pi }{T \,p_- \, \sin \left( \pi / p_- \right)} \right )^{p_-} \qquad \mbox{ (see e.g., \cite[Section  6.3]{[GaPa]})}.$$
It is worth to notice that using this constant related to Dirichlet conditions in a periodic problem is not particularly surprising, as such a constant is also invoked in existence results for cases where the function $p(\cdot)$ is constant, see B. Liu \cite{[Liu]}, and I. Rach\r{u}nkov\'{a} and M. Tvrd\'{y} \cite{[RaT3]}.

\begin{theorem}\label{keyth2}
Assume that the following hold:
\begin{equation}\label{liminf0}
\displaystyle \liminf_{x \to 0+} g(x) > \max _{[0,T]}h,
\end{equation}

\begin{equation}\label{liminfghinfg}
\displaystyle \liminf_{x \to \infty} g(x) > \overline{h} \geq \min _{[0,T]}h > \inf_{(0,\infty)}g,
\end{equation}

\begin{equation}\label{limsupgh}
\displaystyle \limsup_{x \to \infty} \frac{g(x)}{x^{p_--1}} < \lambda_{1, p_-}.
\end{equation}

\noindent Then problem \eqref{pb1} has at least two solutions.
\end{theorem}
\medskip
From Theorem \ref{keyth2} it is immediate that, in the attractive case \eqref{atcase}, if $\overline{h}<0$, then a sufficient condition for problem \eqref{pb1} to have at least two solutions is
$\displaystyle  \min_{[0,T]}h> \inf_{(0,\infty)}g.$
\begin{example}\label{exem1}\emph{Let $\mu_1>\mu_2>0$, $\sigma, \delta >0$, $a\in [0,\lambda_{1, p_-})$ be constants. If $a\in (0,\lambda_{1, p_-})$, then problem
\begin{equation}\label{pb1exem1}
	\left \{
            \begin{array}{ll}
		      (\phi_{p(t)}(u'))'+f(u)u'+\displaystyle \sigma u^{-\mu_1} -\delta u^{-\mu_2}+ a (u^{p_--1}-1) =h(t)\quad \mbox{ in }[0,T],\\
		      u(0)-u(T)=0=u'(0)-u'(T),
			\end{array}
\right.
\end{equation}
has at least two solutions, provided that
\begin{equation}\label{condex1}
\displaystyle \min_{[0,T]}h >\sigma-\delta
\end{equation}
while, if $a=0$ and $\sigma < \delta$ then for \eqref{pb1exem1} to have at least two solutions, besides \eqref{condex1} it suffices to ask that
$\overline{h}<0$. Indeed, Theorem \ref{keyth2} applies with $g(u)=\sigma u^{-\mu_1} -\delta u^{-\mu_2}+ a (u^{p_--1}-1)$; notice that $\sigma- \delta =g(1)\geq \displaystyle \inf_{(0,\infty)}g.$
}
\end{example}

Next, recall that a \textit{lower solution} of problem \eqref{pb1} is a $C^1$-function $\alpha:[0,T]\to(0,\infty)$ with $\phi_{p(\cdot )}(\alpha'( \cdot ))\in C^1$, $\alpha(0)=\alpha(T)$, $\alpha'(0)\geq\alpha'(T)$ and
\begin{equation}\label{lowersol}
    (\phi_{p(t)}(\alpha'))'+f(\alpha)\alpha'+g(\alpha)\geq h(t),\quad (t\in[0,T]).
\end{equation}
Such a lower solution will be called \textit{strict} if the inequality in \eqref{lowersol} is strict. An upper solution is defined by reversing the above inequalities, i.e., an \textit{upper solution} of problem \eqref{pb1} is a $C^1$-function $\beta:[0,T]\to(0,\infty)$ with $\phi_{p(\cdot )}(\beta'( \cdot ))\in C^1$, $\beta(0)=\beta(T)$, $\beta'(0)\leq\beta'(T)$ and
\begin{equation}\label{uppersol}
    (\phi_{p(t)}(\beta'))'+f(\beta)\beta'+g(\beta)\leq h(t),\quad (t\in [0,T]);
\end{equation}
if the inequality \eqref{uppersol} is strict, then we say that $\beta$ is a \textit{strict} upper solution.
\medskip

The second main result is the following broad theorem.

\begin{theorem}\label{keyth}
If there exist strict lower solutions $\alpha_1$, $\alpha_2$ and strict upper solutions $\beta_1$, $\beta_2$ of problem \eqref{pb1} with $\alpha_1<\beta_1<\alpha_2<\beta_2$, then \eqref{pb1} has at least three solutions $u_1$, $u_2$ and $u_3$ such that $\alpha_1<u_1<\beta_1$, $\alpha_2<u_2<\beta_2$ and $\alpha_1<u_3<\beta_2$ with $u_3\nleq\beta_1,\ u_3\ngeq\alpha_2$.
\end{theorem}

As a simple consequence of Theorem \ref{keyth} we have the following multiplicity and localization result.

\begin{corollary}\label{maincor}
If there exist $2m$ $(m\geq2)$ constants $c_i$, $d_i$ $(i=\overline{1,m})$ with
$$0<c_1<d_1<c_2<d_2<\ldots<c_m<d_m,$$
such that
\begin{equation}\label{hgcond}
\max_{i=\overline{1,m}}g(d_i)<h(t)<\min_{i=\overline{1,m}}g(c_i),\quad (t\in[0,T]),
\end{equation}
then problem \eqref{pb1} has at least $2m-1$ solutions in the interval $(c_1,d_m)$.
\end{corollary}
\smallskip

The above Theorem \ref{keyth} and Corollary \ref{maincor} extend the corresponding ones obtained by J.J. Zhang, W.B. Liu, J.B. Ni and T.Y. Chen \cite{[ZLNC]}, both from the point of view of the involved differential operator - which here is with variable exponent, as well as of the nonlinearity, which in our case allows singularities.

\begin{example}\label{exem2}\emph{Consider the problem
\begin{equation}\label{pb1exem}
	\left \{
            \begin{array}{ll}
		      (\phi_{p(t)}(u'))'+f(u)u'+\displaystyle u^{-\mu}\sin u=h(t)\quad \mbox{ in }[0,T],\\
		      u(0)-u(T)=0=u'(0)-u'(T),
			\end{array}
\right.
\end{equation}
If the constant $\mu$ is  positive and $m\geq2$ is an integer, then for any $h\in C$ with
$$-\left [ \left (2m -1/2 \right )\pi \right ]^{-\mu}<h(t)<\left [ \left (2m -3/2 \right )\pi \right ]^{-\mu},\quad (t\in[0,T]),$$
problem \eqref{pb1exem} has at least $2m-1$ solutions in the interval $(\pi/2,(2m -1/2)\pi)$. This follows from Corollary \ref{maincor} with $g(u)=u^{-\mu}\sin u$,
$$c_i:=\left(2(i-1)+\frac{1}{2}\right)\pi\quad\mbox{ and }\quad d_i:=\left(2(i-1)+\frac{3}{2}\right)\pi, \qquad (i=\overline{1,m}).$$
Also, if $\mu \leq 0$, then for any $h\in C$ with
$$-\left ( 3\pi /2 \right )^{-\mu}<h(t)<\left ( \pi /2 \right )^{-\mu},\quad (t\in[0,T]),$$
problem \eqref{pb1exem} has infinitely many solutions. Note that $g$ has an attractive type singularity only if $\mu > 1$.
}
\end{example}

\medskip
In the next two sections we prove Theorems \ref{keyth2} and \ref{keyth} by making use of a continuation theorem due to M. Garc\'{i}a-Huidobro, R. Man\'{a}sevich, J. Mawhin and S. Tanaka  \cite{[HMMT]}, combined with topological degree arguments and the method of lower and upper solutions developed in the recent paper \cite{[JeMaSe]}.

\bigskip
\section{Proof of Theorem \ref{keyth2}}\label{sectiunea2}

\noindent Below, by $\| \cdot \| _{\infty}$ we denote the sup-norm on $C$, while the spaces $C^1$ and $C_T^1$ will be considered with the norm
$\|v\|_1=\|v\|_\infty+\|v'\|_\infty$. By $B(0,\rho)$ we denote the open ball of radius $\rho>0$ in $C_T^1$ and by $\overline B(0,\rho)$ its closure. Also, $\| \cdot \|_{L^q}$  will denote the usual norm on the space $L^q:=L^q([0,T]; \mathbb{R})$, $1\leq q < \infty$.
\medskip

Let $\ell:[0,T]\times\mathbb{R}^2\to\mathbb{R}$ be continuous and $N_{\ell}:C_T^1\to L^1$ be the Nemytskii mapping
associated to $\ell$; recall, this is
$$N_{\ell}(u)(t)=\ell(t,u(t),u'(t)), \quad (u\in C_T^1, \, t\in [0,T]).$$
It is known that $N_{\ell}$ is continuous and sends bounded sets from $C_T^1$  into equi-integrable sets in $L^1$. Also, defining
$$P:C_T^1\to C_T^1,\ \ u\mapsto u(0) \, \mbox{ and }\, Q:L^1\to C_T^1,\ \ h\mapsto \overline{h},$$
we have that $P$ is completely continuous and $Q$ is continuous and maps equi-integrable sets in $L^1$ into relatively compact sets in $C_T^1$.
According to Section 3 in \cite{[HMMT]}, there exists a continuous operator $\mathcal{K}:L^1\to C_T^1$ -- which is independent of ${\ell}$  and sends equi-integrable sets in $L^1$ into relatively compact sets in $C_T^1$, such that
$u\in C^1_T$ is a solution of problem
\begin{equation}\label{pbell}
	\left \{
            \begin{array}{ll}
		      (\phi_{p(t)}(u'))'=\ell(t,u,u')\quad \mbox{ in }[0,T],\\
		      u(0)-u(T)=0=u'(0)-u'(T),
			\end{array}
    \right.
\end{equation}
if and only if it is a fixed point of the completely
continuous mapping
$$\mathcal{G}_{\ell}:C_T^1\to C_T^1,\quad \ v\mapsto Pv+QN_{\ell}(v)+\mathcal{K}N_{\ell}(v).$$
\noindent We make use of the following continuation theorem which is an easy consequence of Theorem 4.1 from \cite{[HMMT]}.
\begin{theorem}\label{thHMMT}
Let $\omega$ be a bounded open set in $C_T^1$ such that the following conditions hold.

\begin{enumerate}
  \item[$(i)$] For each $\lambda\in(0,1]$ the problem
  \begin{equation}\label{pblambda}
	\left \{
            \begin{array}{ll}
		      (\phi_{p(t)}(u'))'=\lambda\ell(t,u,u')\quad \mbox{ in }[0,T],\\
		      u(0)-u(T)=0=u'(0)-u'(T)
			\end{array}
  \right.
\end{equation}
has no solution on $\partial\omega$.
  \item[$(ii)$] The equation
  $$\mathcal{L}_\ell(x):=\frac{1}{T}\int_0^T\ell(t,x,0)dt=0$$
  has no solution on $\partial\omega\cap\mathbb{R}$.
  \end{enumerate}

\noindent Then, denoting by $d_{LS}$ the Leray-Schauder degree and by $d_{B}$ the Brouwer degree, it holds
$$d_{LS}[I-\mathcal{G}_{\ell}, \omega, 0]=-d_B[\mathcal{L}_\ell, \omega \cap \mathbb{R}, 0].$$
In particular, if $d_{LS}[I-\mathcal{G}_{\ell}, \omega, 0]\neq 0$,
then problem \eqref{pbell} has a solution in $\omega$.
\end{theorem}

\medskip
Now, assume hypothesis:

\medskip
\noindent ($H_g$) \textit {there exists a constant $c>0$, such that}
\begin{equation*}\label{constc}
g(c)>\displaystyle \max_{[0,T]}h
\end{equation*}
and define
\begin{equation*}\label{geic}
g_c(x)
=\left\{
                               \begin{array}{lll}
                                 g(x) & \hbox{if $x > c;$} \\
                                 g(c) & \hbox{if $x\leq c$.}
                               \end{array}
                             \right.
\end{equation*}
Then, with $f_0 : \mathbb{R} \to \mathbb{R}$ given by
\begin{equation*}\label{f0}
f_0(x)
=\left\{
                               \begin{array}{lll}
                                 f(x) & \hbox{if $x \geq 0;$} \\
                                 f(0) & \hbox{if $x< 0$,}
                               \end{array}
                             \right.
\end{equation*}
consider the problem
\begin{equation}\label{pbgichom}
	\left \{
            \begin{array}{ll}
		      (\phi_{p(t)}(u'))'=\lambda \, (h(t)-g_c(u)-f_0(u)u')\quad \mbox{ in }[0,T],\\
		      u(0)-u(T)=0=u'(0)-u'(T)
			\end{array}
\right.
\end{equation}
where the parameter $\lambda$ belongs to the interval $(0,1]$.

\medskip
\begin{proposition}\label{diez}
If $u$ is a solution of problem \eqref{pbgichom} with some $\lambda \in (0,1]$, then it holds $u > c$, whence $u$ solves problem
\begin{equation}\label{pbghom}
	\left \{
            \begin{array}{ll}
		      (\phi_{p(t)}(u'))'=\lambda \, (h(t)-g(u)-f(u)u')\quad \mbox{ in }[0,T],\\
		      u(0)-u(T)=0=u'(0)-u'(T).
			\end{array}
\right.
\end{equation}
\end{proposition}
\noindent\begin{proof} Suppose that there exists $t_0\in[0,T]$ such that $u(t_0)=\displaystyle \min_{[0,T]}u \leq c$. If $t_0 \in (0,T)$, then $u'(t_0)=0$ and
$$(\phi_{p(t)}(u'))'_{t=t_0}=\lambda \, (h(t_0)-g(u(t_0))=\lambda \, (h(t_0)-g(c))<0.$$
Thus, we can find $\delta >0$ small enough, such that $\phi_{p(t)}(u'(t))$ is strictly decreasing on $[t_0,t_0+\delta)$. It follows
$$\phi_{p(t)}(u'(t))<\phi_{p(t_0)}(u'(t_0))=0,\quad (t\in(t_0,t_0+\delta)),$$
which shows that $u'(t)<0,$ for all $t\in (t_0,t_0+\delta)$. Hence, $u$ is strictly decreasing on $(t_0,t_0+\delta)$, contradicting $u(t_0)=\displaystyle \min_{[0,T]}u$. If $t_0=0$ or $t_0=T$, then  $u(0)=\displaystyle \min_{[0,T]}u=u(T)$ and $u'(0) \geq 0 \geq u'(T)$ implying that $u'(0)=0$ and, arguing as above with $t_0=0$, we get a contradiction once again.
\end{proof}

\medskip
\begin{proposition}\label{diez1} If
\begin{equation}\label{liminfgh}
\displaystyle \liminf_{x \to \infty} g(x) > \overline{h},
\end{equation}
 then there exists a constant $b=b(h,g,c)>c$ such that, for any $\lambda \in (0,1]$ and $u$ solution of \eqref{pbgichom}, there is some $\xi=\xi(\lambda, u)\in [0,T]$ such that $u(\xi)<b$.
\end{proposition}
\noindent\begin{proof} On account of \eqref{liminfgh}, there is some $b>c$, such that $\overline{h}-g(x)<0$, for all $x\in [b, \infty)$.  As $u$ also solves \eqref{pbghom}, integrating the differential equation in \eqref{pbghom} over $[0,T]$ it follows
\begin{equation}\label{intgh}
0=\displaystyle \int_0^T \left [h(t)-g(u(t)) \right ] \, dt = \int_0^T \left [\overline{h}-g(u(t)) \right ] \, dt.
\end{equation}
Then, assuming that $u(t) \geq b$ for all $t\in [0,T]$, we get
$$ \int_0^T \left [\overline{h}-g(u(t)) \right ] \, dt <0,$$
contradicting \eqref{intgh}.
\end{proof}
\medskip

\begin{remark}\label{remark1} \emph{If \eqref{intgh} holds true, $b$ is as in Proposition \ref{diez1} and $q\in (1, \infty)$, then, for any solution $u$ of \eqref{pbgichom} with some $\lambda \in (0,1]$, we have the estimate
\begin{equation}\label{uintes}
c<  u(t) < b+ \displaystyle \|u'\|_{L^q}T^{1/q'}, \quad (t\in [0,T]),  \qquad \left (1/q+1/q'=1 \right ).
\end{equation}
This is immediate, as follows
$$ u(t) = \displaystyle \int_{\xi}^tu'(\tau ) \, d \tau +u(\xi)< b+ \int_0^T| u'( \tau )| \, d \tau \leq b+  \|u'\|_{L^q}T^{1/q'}.$$
}
\end{remark}

The following lemma can be proved by elementary arguments.
\begin{lemma}\label{elemlema}
Let $u\in C^{1}_T$, $\xi \in [0,T]$ and $u_{\xi}:[0,T] \to \mathbb{R}$ be defined by
\begin{equation}\label{uxi}
u_{\xi}(t)
=\left\{
                               \begin{array}{lll}
                                 u(t+\xi)-u(\xi) & \hbox{if $0 \leq t \leq T-\xi$}; \\
                                 u(t+\xi-T)-u(\xi) & \hbox{if $T-\xi < t \leq T$}.
                               \end{array}
                             \right.
\end{equation}
Then $u_{\xi} \in C^1$, $u_{\xi}(0)=0=u_{\xi}(T)$ and
\begin{equation}\label{uxiu}
\|u_{\xi}+u(\xi)\|_{L^q}=\|u\|_{L^q} ,
\end{equation}
\begin{equation}\label{upxiup}
\|u'_{\xi}\|_{L^q}=\|u'\|_{L^q} ,
\end{equation}
for any $q\in (1, \infty)$.
\end{lemma}

\medskip
\begin{proposition}\label{diez12}
Assume \eqref{liminfgh} and \eqref{limsupgh}. Then there exists $r_1>r>c$ such that if $u$ is a solution of \eqref{pbgichom} for some $\lambda \in (0,1]$, the following hold:
\begin{equation}\label{estu}
 c<u(t)<r, \quad (t\in [0,T]),
\end{equation}
\begin{equation}\label{estunu}
 \|u\|_1 <r_1.
\end{equation}
\end{proposition}
\noindent\begin{proof} By virtue of \eqref{limsupgh}, there exists $\varepsilon\in (0, \lambda_{1, p_-})$ and $x_{\varepsilon} >c$ such that
$$\displaystyle g(x) x<(\lambda_{1, p_-}-\varepsilon) x^{p_-}, \quad (x >x_{\varepsilon}).$$
Thus, with $M_{\varepsilon}:=\displaystyle  \max_{x\in [c, x_{\varepsilon}]}|g(x)| x\geq0$, we have
\begin{equation}\label{estimg}
g(x)x < (\lambda_{1, p_-}-\varepsilon) x^{p_-}+M_{\varepsilon}, \quad (x\geq c).
\end{equation}
Let $u$ be a solution of \eqref{pbgichom} for some $\lambda \in (0,1]$. Since $u>c$ and it also solves \eqref{pbghom}, multiplying the differential equation in \eqref{pbghom} by $u$ and integrating by parts over $[0,T]$, we derive that
$$ \displaystyle -\int _0^T|u'(t)|^{p(t)}\, dt=\lambda \left (\int _0^T h(t) u(t) \, dt - \int _0^Tg(u(t)) u(t) \, dt \right ).$$
Using \eqref{estimg}, we estimate
\begin{eqnarray*}
\displaystyle
  \|u'\|_{L^{p_-}}^{p_-}&=&\int _0^T|u'(t)|^{p_-}\, dt=\int_{[ |u'| \leq 1]}|u'(t)|^{p_-}\, dt+\int_{[ |u'| > 1]}|u'(t)|^{p_-}\, dt\\
    &\leq&T+\int _0^T|u'(t)|^{p(t)}\, dt\\
    &\leq&T+\|h\|_{L^{p_-'}} \|u\|_{L^{p_-}}+ \int_0^T \left [ (\lambda_{1, p_-}-\varepsilon) |u(t)|^{p_-}+M_{\varepsilon} \right ] \, dt,\\
\end{eqnarray*}
whence,
\begin{equation}\label{estinormpm}
\|u'\|_{L^{p_-}}^{p_-}\leq  (\lambda_{1, p_-}-\varepsilon) \|u\|_{L^{p_-}}^{p_-} + \|h\|_{L^{p_-'}} \|u\|_{L^{p_-}}+k_{\varepsilon},
\end{equation}
with $k_{\varepsilon}:= T (1+M_{\varepsilon})$. Next, let $b$ and $\xi$ be as in Proposition \ref{diez1}, that is $u(\xi)<b$, and let $u_{\xi}$ be defined by \eqref{uxi}.
From \eqref{uxiu} and the variational characterization of $\lambda_{1, p_-}$ (see e.g., \cite[Remark  6.3.3]{[GaPa]}):
$$\lambda_{1, p_-}=\displaystyle \inf \left\{ \frac{\|v'\|^{p_-}_{L^{p_-}}}{\|v\|^{p_-}_{L^{p_-}}} \, : \, v\in W^{1,p_-}_0(0,T) \setminus \{ 0 \} \right \},$$
it follows
$$\|u\|_{L^{p_-}}=\|u_{\xi}+u(\xi)\|_{L^{p_-}}\leq \|u_{\xi}\|_{L^{p_-}}+b \, T^{1/p_-}\leq \frac{\|u_{\xi}'\|_{L^{p_-}}}{\lambda_{1, p_-}^{1/p_-}}+b \, T^{1/p_-}.$$
Then, by \eqref{upxiup} and \eqref{estinormpm}, we obtain
\begin{eqnarray*}
\displaystyle
  \|u_{\xi}'\|_{L^{p_-}}^{p_-} &=&\|u'\|_{L^{p_-}}^{p_-}\\
  &\leq& \frac{\lambda_{1, p_-}-\varepsilon }{\lambda_{1, p_-}}\left (\|u_{\xi}'\|_{L^{p_-}}+\lambda_{1, p_-}^{1/p_-} \, b \, T^{1/p_-} \right )^{p_-}+\frac{\|h\|_{L^{p_-'}}}{\lambda_{1, p_-}^{1/p_-}} \left ( \|u_{\xi}'\|_{L^{p_-}}  +\lambda_{1, p_-}^{1/p_-}\, b \, T^{1/p_-}\right )+k_{\varepsilon},\\
    \end{eqnarray*}
which, denoting $y:=\|u_{\xi}'\|_{L^{p_-}}$, writes
$$E(y):=y^{p_-} -\frac{\lambda_{1, p_-}-\varepsilon }{\lambda_{1, p_-}}\left (y+k_1 \right )^{p_-}-k_2 y-k_3\leq 0,$$
with the non-negative coefficients $k_1, k_2, k_3$ depending on $T,h,p_-,g,c,\varepsilon$. Since $E(y) \to \infty$, as $y \to \infty$, we infer that
 there exists $x_0=x_0(T,h,p_-,g,c,\varepsilon)>0$, so that $\|u'\|_{L^{p_-}} =\|u_{\xi}'\|_{L^{p_-}} \leq x_0.$ From \eqref{uintes} we get that \eqref{estu} holds true with $r:= b+ \displaystyle x_0T^{1/p_-'}$.

\medskip
Next, we estimate $\|u'\|_{\infty}$. For this, let $t_0\in [0,T]$ be with $u'(t_0)=0$ and, define $\displaystyle F(x)=\int _0^x f(\tau) \, d\tau$, ($x \geq 0$). Integrating the equation in \eqref{pbghom} between $t_0$ and $t\in[0,T]$, we have
\begin{eqnarray*}
\displaystyle
  \phi_{p(t)}(u'(t))&=&\int _{t_0}^t \left (\phi_{p(\tau)}(u'(\tau)) \right )'\, d\tau \\
  &=&\lambda \left ( \int_{t_0}^t h(\tau ) \, d\tau- \int_{t_0}^t g(u(\tau )) \, d\tau
  -\int_{t_0}^t \left ( F(u(\tau )) \right )' \, d\tau    \right ).\\
   \end{eqnarray*}
By \eqref{estu}, it follows
\begin{equation*}
\displaystyle |u'(t)|^{p(t)-1}=\left | \phi_{p(t)}(u'(t)) \right |<\| h \|_{L^1} +T \max_{[c ,r]}|g| + 2\max_{[c ,r]}|F| +1=:r_0,  \quad (t\in [0,T]),
\end{equation*}
which yields
\begin{equation}\label{estuprim}
\displaystyle \|u'\|_{\infty} < \max_{t\in[0,T]}  r_0^{1/(p(t)-1)}\leq r_0^{1/(p_--1)}.
\end{equation}
Therefore, from estimations \eqref{estu} and \eqref{estuprim}, we conclude that inequality \eqref{estunu} holds with $\displaystyle r_1=r+r_0^{1/(p_--1)}$ and the proof is complete.
\end{proof}

\medskip
\begin{remark}\label{remark2} \emph{Using a function of the type provided in Lemma \ref{elemlema} within the previous proof allows to apply the variational characterization of the first eigenvalue of the one-dimensional $p_-$-Laplacian with Dirichlet boundary conditions, even though the original function $u$ satisfies periodic boundary conditions. This idea seems to originate in the proof of Theorem 1 in \cite{[Liu]}, dealing with a system involving a constant exponent $p$. Also,  see the proof of Theorem 3.5 from \cite{[RaT3]} for a somewhat alternative variant in the case of a scalar equation.}
\end{remark}

\medskip
Now, we proceed with the {\it proof} of Theorem \ref{keyth2}.

\medskip
On account of Proposition \ref{diez}, we have to show that problem \eqref{pbgichom} with $\lambda =1$, that is
\begin{equation}\label{pblambda1}
	\left \{
            \begin{array}{ll}
		      (\phi_{p(t)}(u'))'=h(t)-g_c(u)-f_0(u)u'\quad \mbox{ in }[0,T],\\
		      u(0)-u(T)=0=u'(0)-u'(T),
			\end{array}
\right.
\end{equation}
has at least two solutions.

\medskip
From \eqref{liminf0}, there exists $c>0$ such that
$$\displaystyle g(x) > \max_{[0,T]}h \geq \overline{h}, \quad (x\in (0,c])$$
(hence, hypothesis ($H_g$) is fulfilled) and by \eqref{liminfghinfg}, we can find $c_1>c$ and $x_0\in (c, c_1)$, so that
$$\displaystyle g(x) > \overline{h}, \quad (x\in [c_1, \infty))$$
and
\begin{equation}\label{ixzero}
\displaystyle  g(x_0)=\min_{[c,c_1]}g=\inf_{(0,\infty)}g <\min_{[0,T]}h \leq\overline{h}.
\end{equation}
We will make use of Theorem \ref{thHMMT} with $\ell=\ell_c$,
$$\ell_c(t,x,y):= h(t)-g_c(x)-f_0(x)\,y, \quad  ((t,x,y)\in [0,T] \times \mathbb{R}^2),$$
whence,
$$\mathcal{L}_{\ell_c}(x):=\frac{1}{T}\int_0^T\ell_{c}(t,x,0) \, dt =\overline{h}-g_c(x), \qquad (x\in \mathbb{R}),$$
the Nemytskii mapping $N_{\ell_{c}}:C_T^1\to L^1$
associated to $\ell_{c}$, and the corresponding fixed point operator
$$\mathcal{G}_{c}\equiv \mathcal{G}_{\ell_{c}}:C_T^1\to C_T^1,\quad \ v\mapsto Pv+QN_{\ell_{c}}(v)+\mathcal{K}N_{\ell_{c}}(v).$$

\smallskip
By Proposition \ref{diez12} there exists $R>c_1$ such that any solution $u$ of \eqref{pbgichom} for some $\lambda \in (0,1]$ lies in the open set
$$\Omega_R:=\{v\in C_T^1:\ c<v<R,\ \|v\|_1<R\}.$$
Clearly, \eqref{pbgichom} has no solution on $\partial \Omega_R$ and $\partial \Omega_R \cap \mathbb{R} =\{ c, R\}$. Also, we have
$$\displaystyle \mathcal{L}_{\ell_c}(c) =\overline{h}-g(c)<0 \quad \mbox{ and } \quad \displaystyle \mathcal{L}_{\ell_c}(R) =\overline{h}-g(R)<0$$
and, by Theorem \ref{thHMMT} with $\omega=\Omega_R$, we get
\begin{equation}\label{dlsbc}
d_{LS}[I-\mathcal{G}_{c}, \Omega _R, 0]=-d_B[\mathcal{L}_{\ell_c}, (c,R), 0]=0.
\end{equation}
Next, consider
$$ \Omega_0:=\{v\in C_T^1:\ c<v<x_0,\ \|v\|_1<R\},$$
which is a subset of $\Omega_R$. We {\it claim} that if  $u$ is a solution of \eqref{pbgichom} for some $\lambda \in (0,1]$, then
$u\notin \partial \Omega_0=\overline{\Omega}_0 \setminus \Omega_0$. Indeed, assume by contradiction that this is not true. Then, from $u\in \overline{\Omega}_0\cap \Omega_R$, it follows
\begin{equation*}
c < u\leq x_0 \, \, (< R), \quad  \|u\|_1 < R
\end{equation*}
and, as $u\notin \Omega_0$, we infer that there is some $t_0\in [0,T]$ with $\displaystyle u(t_0) =\max_{[0,T]} u =x_0$. If $t_0 \in (0,T)$, then $u'(t_0)=0$ and, by \eqref{ixzero},
$$(\phi_{p(t)}(u'))'_{t=t_0}=\lambda \, (h(t_0)-g(u(t_0))\geq\lambda \, (\min_{[0,T]}h-g(x_0))>0.$$
Thus, we can find $\delta >0$ small enough, such that $\phi_{p(t)}(u'(t))$ is strictly increasing on $[t_0,t_0+\delta)$. It follows
$$\phi_{p(t)}(u'(t))>\phi_{p(t_0)}(u'(t_0))=0,\quad (t\in(t_0,t_0+\delta)),$$
which shows that $u'(t)>0,$ for all $t\in (t_0,t_0+\delta)$. Hence, $u$ is strictly increasing on $(t_0,t_0+\delta)$, contradicting $u(t_0)=\displaystyle \max_{[0,T]}u$. If $t_0=0$ or $t_0=T$, then $u(0)=\displaystyle \max_{[0,T]}u=u(T)$ and $u'(0) \leq 0 \leq u'(T)$ implying that $u'(0)=0$ and, arguing as above with $t_0=0$, we get a contradiction once again. Thus, the claim is true.

\medskip
We have $\partial \Omega_0 \cap \mathbb{R} =\{ c, x_0\}$ and
$$\displaystyle \mathcal{L}_{\ell_c}(c) =\overline{h}-g(c)<0 <\overline{h}-g(x_0)=\mathcal{L}_{\ell_c}(x_0).$$
Therefore, by Theorem \ref{thHMMT} with $\omega=\Omega_0$, one has
\begin{equation}\label{dlsb0}
d_{LS}[I-\mathcal{G}_{c}, \Omega _0, 0]=-d_B[\mathcal{L}_{\ell_c}, (c,x_0), 0]=-1,
\end{equation}
whence, we conclude that problem \eqref{pblambda1} has a solution in $\Omega_0$. Next, as $\Omega_R \setminus \partial \Omega_0=\Omega_0 \cup \left ( \Omega_R \setminus \overline{\Omega}_0 \right )$, using \eqref{dlsbc}, \eqref{dlsb0} and the excision-additivity property of the Leray-Schauder degree, it follows

\begin{eqnarray*}
  0&=&d_{LS}[I-\mathcal{G}_{c},\Omega_R,0]=d_{LS}[I-\mathcal{G}_{c},\Omega_R\setminus \partial \Omega_0,0]\\
    &=&d_{LS}[I-\mathcal{G}_{c},\Omega_0 \cup \left ( \Omega_R \setminus \overline{\Omega}_0 \right ),0]\\
    &=&d_{LS}[I-\mathcal{G}_{c},\Omega_0,0]+d_{LS}[I-\mathcal{G}_{c},\Omega_R \setminus \overline{\Omega}_0,0]\\
    &=&-1+d_{LS}[I-\mathcal{G}_{c},\Omega_R \setminus \overline{\Omega}_0,0],
\end{eqnarray*}
or,
$$d_{LS}[I-\mathcal{G}_{c},\Omega_R \setminus \overline{\Omega}_0,0]=1.$$
This implies that \eqref{pblambda1} has a second solution in $\Omega_R \setminus \overline{\Omega}_0$, and the proof is complete. $\Box$

\bigskip
\section{Proof of Theorem \ref{keyth}}\label{sectiunea3}

\noindent The following result has a classical statement.
\begin{proposition}\label{lurelation}
If problem \eqref{pb1} has a strict lower solution $\alpha$ and a strict upper solution $\beta$ such that $\alpha\leq\beta$, then actually $\alpha<\beta$ and \eqref{pb1} has a solution $u$ with $\alpha<u<\beta$.
\end{proposition}
\noindent\begin{proof}
From Theorem 3.3 in \cite{[JeMaSe]} one has that problem \eqref{pb1} has a solution $u$ with $\alpha\leq u\leq\beta$ and we conclude the proof by showing that these inequalities are strict, i.e. $\alpha<u<\beta$. We prove  inequality $\alpha < u$; similar argument for $u< \beta$.
\smallskip

Suppose by contradiction that there is some $t_0\in[0,T]$ such that $\alpha(t_0)=u(t_0)$.
If $t_0\in(0,T)$, as $t_0$ is a maximum point for $\alpha-u$, it holds $\alpha'(t_0)=u'(t_0)$ and there is a sequence $\{t_k\}$ in $(t_0, T)$ converging to $t_0$, such that $\alpha'(t_k)\leq u'(t_k)$.
Since $\phi_{p(t)}: \mathbb{R} \to \mathbb{R}$ is an increasing homeomorphism for all $t\in [0,T]$, one has
$$\phi_{p(t_k)}(\alpha'(t_k))-\phi_{p(t_0)}(\alpha'(t_0))\leq\phi_{p(t_k)}(u'(t_k))-\phi_{p(t_0)}(u'(t_0)),$$
implying that
\begin{equation}\label{phiineg}
   \left(\phi_{p(t)}(\alpha'(t))\right)_{t=t_0}'\leq\left(\phi_{p(t)}(u'(t))\right)_{t=t_0}'.
\end{equation}
On the other hand, using that $\alpha$ is a strict lower solution of \eqref{pb1}, we get
\begin{eqnarray*}
  \left(\phi_{p(t)}(\alpha'(t))\right)_{t=t_0}' &>& h(t_0)-g(\alpha(t_0))-f(\alpha(t_0))\alpha'(t_0)\\
  &=& h(t_0)-g(u(t_0))-f(u(t_0))u'(t_0)=\left(\phi_{p(t)}(u'(t))\right)_{t=t_0}',
\end{eqnarray*}
contradicting \eqref{phiineg}.
If $t_0=0$ or $t_0=T$, then $\alpha(0)=u(0)$ and $\alpha(T)=u(T)$. As $0$ is a maximum point for $\alpha-u$, there is a sequence $\{t_k\}$ in $(0, T)$ converging to $0$ and $0\geq\alpha'(t_k)-u'(t_k)$, implying that $\alpha'(0)\leq u'(0)$. In a similar way, $T$ being a maximum point of $\alpha-u$, there exist a sequence $\{s_k\}$ in $(0, T)$ converging to $T$ with $0\leq\alpha'(s_k)-u'(s_k)$, which yields $\alpha'(T)\geq u'(T)$.
Since $\alpha$ is a lower solution of \eqref{pb1}, one has $\alpha'(0)\geq\alpha'(T)$ and using this, we deduce that $\alpha'(0)-u'(0)=0=\alpha'(T)-u'(T)$. Then, as above, we obtain
$$\left(\phi_{p(t)}(\alpha'(t))\right)_{t=0}'\leq\left(\phi_{p(t)}(u'(t))\right)_{t=0}'$$
and using that $\alpha$ is a strict lower solution, we again get a contradiction.  Consequently, $\alpha<u$ and the proof is complete.
\end{proof}
\medskip

 Next, we give the {\it proof} of Theorem \ref{keyth} in two steps.
\medskip

\noindent \textit{{\bf Step  I}.} Let $\alpha$ be a strict lower solution, respectively $\beta$ a strict upper solution of \eqref{pb1}. We introduce the cut-off function
$\gamma_{\alpha,\beta}:[0,T]\times\mathbb{R}\to(0,\infty)$ by
$$\gamma_{\alpha,\beta}(t,x):=\left \{
            \begin{array}{lll}
		      \beta(t),\quad &\mbox{ if}& x>\beta(t),\\
		      x,\quad\ &\mbox{ if}& \alpha(t)\leq x\leq\beta(t),\\
              \alpha(t),\quad &\mbox{ if}& x<\alpha(t),
			\end{array}
\right.$$
and define $\ell_{\alpha,\beta}:[0,T]\times\mathbb{R}^2\to\mathbb{R}$ by $$\ell_{\alpha,\beta}(t,x,y):=h(t)-g(\gamma_{\alpha,\beta}(t,x))-f(\gamma_{\alpha,\beta}(t,x))y+x-\gamma_{\alpha,\beta}(t,x).$$

 Consider the modified problem
\begin{equation}\label{pbmod}
	\left \{
            \begin{array}{ll}
		      (\phi_{p(t)}(u'))'=\ell_{\alpha,\beta}(t,u,u')\quad \mbox{ in }[0,T],\\
		      u(0)-u(T)=0=u'(0)-u'(T)
			\end{array}
\right.
\end{equation}
and and its homotopic variant
\begin{equation}\label{pbmodhom}
	\left \{
            \begin{array}{ll}
		      (\phi_{p(t)}(u'))'=\lambda \, \ell_{\alpha,\beta}(t,u,u')\quad \mbox{ in }[0,T],\\
		      u(0)-u(T)=0=u'(0)-u'(T),
			\end{array}
\right.
\end{equation}
where the parameter $\lambda$ belongs to $(0,1]$.
\medskip

 In the proof of Theorem 3.3 in \cite{[JeMaSe]} the following are shown:
\smallskip

\noindent ${\bf I(i)}$ if $u$ is a solution of \eqref{pbmod}, then $\alpha \leq u \leq \beta$, hence $u$ is also a solution of problem \eqref{pb1} and from Proposition \ref{lurelation} one has that $\alpha<u<\beta$;

\smallskip

\noindent ${\bf I(ii)}$ there is a positive constant $M_{\alpha, \beta}>\| \beta \|_{\infty},$ such that
 \begin{equation}\label{M1}
     h(t)-g(\alpha(t))-M_{\alpha, \beta}-\alpha(t)<0<h(t)-g(\beta(t))+M_{\alpha, \beta}-\beta(t) \quad (t\in[0,T])
\end{equation}
 and any possible solution $u=u_{\lambda}$ of the problem \eqref{pbmodhom} with some $\lambda \in (0,1]$, belongs to the open ball $B(0, M_{\alpha, \beta})$; actually, the reasoning in \cite{[JeMaSe]} is made with the parameter $\lambda$ in the open interval $(0,1)$, but it also works for $\lambda \in (0,1]$.

\bigskip

\noindent ${\bf I(iii)}$ We apply Theorem \ref{thHMMT} with $\ell=\ell_{\alpha,\beta}$. Thus, let $N_{\ell_{\alpha,\beta}}:C_T^1\to L^1$ be the Nemytskii mapping
associated to $\ell_{\alpha,\beta}$ and the fixed point operator
$$\mathcal{G}_{\alpha,\beta}\equiv \mathcal{G}_{\ell_{\alpha,\beta}}:C_T^1\to C_T^1,\quad \ v\mapsto Pv+QN_{\ell_{\alpha,\beta}}(v)+\mathcal{K}N_{\ell_{\alpha,\beta}}(v).$$ Set
$$\mathcal{L}_{\ell_{\alpha,\beta}}(x):=\frac{1}{T}\int_0^T\ell_{\alpha, \beta}(t,x,0)dt \qquad (x\in \mathbb{R}).$$
Let $M_{\alpha , \beta}$ be the one in I(ii) and $M \geq M_{\alpha , \beta}$. Then, clearly, we have that any possible solution $u=u_{\lambda}$ of \eqref{pbmodhom} with some $\lambda \in (0,1]$, lies in $\omega=B(0, M)$. Also, from \eqref{M1}, it follows $\ell_{\alpha,\beta}(t,-M,0)<0<\ell_{\alpha,\beta}(t,M,0)$, for all $t\in [0,T]$. This implies
$$\mathcal{L}_{\ell_{\alpha,\beta}}(-M)=\frac{1}{T}\int_0^T\ell_{\alpha,\beta}(t,-M,0)dt<0<\frac{1}{T}\int_0^T\ell_{\alpha,\beta}(t,M,0)dt=\mathcal{L}_{\ell_{\alpha,\beta}}(M)$$
and, as $\partial B(0,M) \cap \mathbb{R}= \{-M,M\}$, by Theorem \ref{thHMMT}, we get
\begin{equation}\label{dlsb}
d_{LS}[I-\mathcal{G}_{\alpha,\beta}, B(0, M), 0]=-d_B[\mathcal{L}_{\ell_{\alpha,\beta}}, (-M,M), 0]=-1.
\end{equation}
\bigskip

\noindent $ {\bf \sl I(iv)}$ Let $M$ be as in I(iii), that is $M \geq M_{\alpha , \beta}$, and define
$$\Omega:=\{u\in C_T^1:\ \alpha<u<\beta,\ \|u\|_1<M\}.$$
From I(iii) and I(i) we have that $\mathcal{G}_{\alpha,\beta}$ is fixed points free on $\overline{B}(0, M)\setminus \Omega$. Then, \eqref{dlsb} and
the excision property of the Leray-Schauder degree yields
$$d_{LS}[I-\mathcal{G}_{\alpha,\beta},\Omega,0]=d_{LS}[I-\mathcal{G}_{\alpha,\beta},B(0, M),0]=-1.$$
\medskip

\noindent \textit{{\bf Step  II}.} On account of I(ii) we choose the corresponding constants $M_{\alpha_1,\beta_1}$, $M_{\alpha_2,\beta_2}$, $M_{\alpha_1,\beta_2}$ and denote $M:=\max\{M_{\alpha_1,\beta_1}, M_{\alpha_2,\beta_2}, M_{\alpha_1,\beta_2}\}$. Then, setting
$$\Omega_1:=\{u\in C_T^1:\ \alpha_1<u<\beta_1,\ \|u\|_1<M\},$$
$$\Omega_2:=\{u\in C_T^1:\ \alpha_2<u<\beta_2,\ \|u\|_1<M\},$$
$$\Omega_3:=\{u\in C_T^1:\ \alpha_1<u<\beta_2,\ \|u\|_1<M\},$$
from I(iv) we have:
\begin{equation}\label{degG}
    d_{LS}[I-\mathcal{G}_{\alpha_1,\beta_1},\Omega_1,0]=d_{LS}[I-\mathcal{G}_{\alpha_2,\beta_2},\Omega_2,0]=
d_{LS}[I-\mathcal{G}_{\alpha_1,\beta_2},\Omega_3,0]=-1.
\end{equation}
But, as $\mathcal{G}_{\alpha_1,\beta_1}=\mathcal{G}_{\alpha_1,\beta_2}$ on $\overline{\Omega}_1$, respectively $\mathcal{G}_{\alpha_2,\beta_2}=\mathcal{G}_{\alpha_1,\beta_2}$ on $\overline{\Omega}_2$, the operator $\mathcal{G}_{\alpha_1,\beta_2}$ is fixed points free on $\partial \Omega_1 \cup \partial \Omega_2$ and
equality \eqref{degG} becomes
\begin{equation}\label{degGll}
    d_{LS}[I-\mathcal{G}_{\alpha_1,\beta_2},\Omega_1,0]=d_{LS}[I-\mathcal{G}_{\alpha_1,\beta_2},\Omega_2,0]=
d_{LS}[I-\mathcal{G}_{\alpha_1,\beta_2},\Omega_3,0]=-1.
\end{equation}
The sets $\Omega_1$, $\Omega_2$ and $\Omega_3\setminus\overline{\Omega_1\cup\Omega_2}$ are pairwise disjoint and
it is not difficult to check that
$$\Omega_3\setminus\partial\left(\Omega_1\cup\Omega_2\right)=\Omega_1\cup\Omega_2\cup\left(\Omega_3\setminus\overline{\Omega_1\cup\Omega_2}\right),$$
$$\partial\left(\Omega_3\setminus\overline{\Omega_1\cup\Omega_2}\right)\subset\partial\Omega_1\cup\partial\Omega_2\cup\partial\Omega_3
\quad \mbox{and}\quad \partial\left(\Omega_1\cup\Omega_2\right)=\partial\Omega_1\cup\partial\Omega_2.$$
This, together with \eqref{degGll} and the excision-additivity property of the Leray-Schauder degree, yield
\begin{eqnarray*}
  -1&=&d_{LS}[I-\mathcal{G}_{\alpha_1,\beta_2},\Omega_3,0]=
    d_{LS}[I-\mathcal{G}_{\alpha_1,\beta_2},\Omega_3\setminus\partial\left(\Omega_1\cup\Omega_2\right),0]\\
    &=&d_{LS}[I-\mathcal{G}_{\alpha_1,\beta_2},\Omega_1\cup\Omega_2\cup\left(\Omega_3\setminus\overline{\Omega_1\cup\Omega_2}\right),0]\\
    &=&d_{LS}[I-\mathcal{G}_{\alpha_1,\beta_2},\Omega_1,0]+d_{LS}[I-\mathcal{G}_{\alpha_1,\beta_2},\Omega_2,0]+d_{LS}[I-\mathcal{G}_{\alpha_1,\beta_2},\Omega_3\setminus\overline{\Omega_1\cup\Omega_2},0]\\
    &=&-2+d_{LS}[I-\mathcal{G}_{\alpha_1,\beta_2},\Omega_3\setminus\overline{\Omega_1\cup\Omega_2},0],
\end{eqnarray*}
whence $d_{LS}[I-\mathcal{G}_{\alpha_1,\beta_2},\Omega_3\setminus\overline{\Omega_1\cup\Omega_2},0]=1$. We conclude that there exist three fixed points $u_1$, $u_2$, $u_3$ of $\mathcal{G}_{\alpha_1,\beta_2}$, i.e. solutions of problem \eqref{pbmod}, such that $u_1\in\Omega_1$, $u_2\in\Omega_2$ and
\begin{equation}\label{utrei}
u_3\in\Omega_3\setminus\overline{\Omega_1\cup\Omega_2}=\Omega_3\setminus\left ( \overline{\Omega_1}\cup\overline{\Omega_2}\right ).
\end{equation}
By I(i) this means that $u_1$, $u_2$, $u_3$ solve problem \eqref{pb1} and one has that $\alpha_1<u_1<\beta_1$, $\alpha_2<u_2<\beta_2$ and $\alpha_1<u_3<\beta_2$. Also,
from \eqref{utrei} and
$$\{u\in C_T^1:\ \alpha_1<u\leq\beta_1,\ \|u\|_1<M\} \subset \overline{\Omega}_1, \quad\{u\in C_T^1:\ \alpha_2\leq u<\beta_2,\ \|u\|_1<M\}\subset \overline{\Omega}_2$$
it follows that $u_3\nleq\beta_1,\ u_3\ngeq\alpha_2$ and the proof is complete. $\Box$

\end{document}